\documentclass[A4,11pt]{article}

\usepackage{geometry}

\usepackage{authblk}

\usepackage{amssymb,amsmath,amsthm}

\usepackage{mathtools,enumitem}
\usepackage[linktoc=all,hidelinks]{hyperref}

\DeclareMathOperator{\ord}{ord}

\newcommand{\bra}[1]{\langle#1\rangle}
\newcommand{\F}[1]{\widehat{\mathbf 1}_{#1}}

\newtheorem{Thm}{Theorem}
\newtheorem{Lm}{Lemma}
\newtheorem{Prop}{Proposition}

\title{Spectral Sets of Smallest Prime Divisor Sizes \\ in Finite Abelian Groups}
\author{Weiqi Zhou\thanks{zwq@xzit.edu.cn}}
\affil{\small School of Mathematics and Statistics, Xuzhou University of Technology \\  {\footnotesize Lishui Road 2, Yunlong District, Xuzhou, Jiangsu Province, China 221018}}
\date{}							

\begin{document}
\maketitle
\begin{abstract}
We use a new algebraic method to prove that if a spectral set in a finite Abelian group $G$ has size $p$, where $p$ is the smallest prime divisor of $|G|$, then it is also a tile in the group. Let $n$ be the maximal element order of $G$, $\zeta_n$ an primitive $n$-th root of unity, and $p^k$ the maximal $p$-power divisor of $n$. The proof is by inspecting the projection of the spectral set into the quotient of $G$ by its maximal $p$-subgroup. The projection is partially realized as a ring homomorphism from the ring $\mathbb Z[\zeta_n]$ to its quotient by the ideal $\bra{1-\zeta_{p^k}}$.  \\

{\noindent
}
\end{abstract}
 
\section{Introduction}
Let $G$ be a finite Abelian group. If $A,B\subseteq G$ and $\{A+b\}_{b\in B}$ forms a partition of $G$, then $(A,B)$ is called a \emph{tiling pair} in $G$, both $A,B$ are called \emph{tiling sets} (or \emph{tiles}) in $G$, and they are said to be \emph{tiling complements} (or \emph{co-tiles}) of each other. 

Let $\mathbb Z_n=\{0,1,\ldots,n-1\}$ be the additive cyclic group of $n$ elements, and let $\zeta_n=e^{2\pi\mathbf i/n}$ be a primitive $n$-th root of unity. The dual group of $G$ is composed of all group characters $\{\chi_s\}_{s\in G}$. Fix a decomposition 
$$G=\mathbb Z_{n_1}\times\ldots\times\mathbb Z_{n_d},$$
then the characters can be realized as  
\begin{equation} \label{EqChi}
\chi_s(t)=\prod_{k=1}^d\zeta_{n_k}^{s_kt_k}
\end{equation}
with $s=(s_1,\ldots, s_d)\in G, t=(t_1,\ldots, t_d)\in G$. 

If $A,S\subseteq G$ and the set of characters $\{\chi_s(t)\}_{s\in S}$ is an orthogonal basis on $\ell^2(A)$, then $(A,S)$ is called a \emph{spectral pair} in $G$, both $A,S$ are called \emph{spectral sets} in $G$, and they are said to be \emph{spectra} of each other. 

The $|G|\times |G|$ unnormalized Fourier matrix $F_{G}=[\chi_s(t)]_{s,t\in G}$ is the character table of $G$, and is a Hadamard matrix (i.e., a complex unitary matrix with unimodular entries), the usual $n\times n$ unnormalized DFT matrix corresponds to $G=\mathbb Z_n$. We use the notation $F_{G}[A, S]$ for the submatrix whose row indices are from $A\subseteq G$, and whose column indices are from $S\subseteq G$. It is easy to see that $(A,S)$ is a spectral pair if and only if the submatrix $F_{G}[A,S]$ remains a Hadamard matrix. 

The concepts of a tiling set (i.e., a set that can partition the entire group merely by translations) and a spectral set (i.e., a set that admits orthogonal characters) are also valid in other locally compact Abelian groups. The question of whether they are equivalent is known as the Fuglede conjecture \cite{fuglede1974}. The conjecture is disproved in $\mathbb R^d, \mathbb Z^d, \mathbb Z_n^d$ for $d\ge 3$ \cite{farkas2006, matolcsi2006, kolounzakis2006, matolcsi2005, tao2004}, and very recently for $d=2$ \cite{zhang2026} as well. It remains open for $d=1$. 

Taking into account the latest rationality result \cite{fu2026}, and combined with \cite{dutkay2014, iosevich2013, wang1996}, one can see that the conjecture on $\mathbb R$ and on finite cyclic groups are equivalent. For finite cyclic groups, the tiling to spectral direction is primarily known for $n$ being prime powers \cite{wang1997}, the product of two prime powers \cite{coven1999, laba2002}, the product of three prime squares \cite{laba2022, laba2025}, and a square-free number \cite{malikiosis2022}. The spectral to tiling direction is typically more difficult and has only been known for a small part of the aforementioned cases (namely $n=pqrs$ for distinct prime $p,q,r,s$ \cite{kiss2022}; $n=p^kqr$ for distinct primes $p,q,r$ with $k\in\mathbb N$ \cite{zhang2024}, and $n=p^aq^b$ for certain $p,q,a,b$ \cite{malikiosis2022}, very recently they have been extended to $n$ being a square-free number \cite{tan2026}, and $n=p^aq^b$ for all primes $p,q$ and all $a,b\in\mathbb N$ \cite{song2026}). 

It is known that if a tiling set is of prime size, then it must tile periodically \cite{szegedy1998}, and is spectral \cite{zhou2026}. The purpose of this short note is to prove:
\begin{Thm} \label{ThmMain}
Let $A$ be a spectral set in a finite Abelian group $G$, if $|A|=p$ is the smallest prime divisor of $|G|$, then $A$ must also be a tile in $G$.
\end{Thm}

The key ingredient in the proof of Theorem \ref{ThmMain} is the quotient map in Proposition \ref{PropR} that partially realizes projections into subgroups of $G$ (which makes it potentially useful since it allows an induction to be carried out in more complicated cases). The method is developed from the technique used in \cite{loukaki2025} (though it deals with a different problem in discrete Fourier analysis). Theorem \ref{ThmMain} also extends an existing result of \cite[Theorem 2.1]{matolcsi2006} that asserts spectral sets of sizes $2,3,5$ are tiling.

\section{Preliminaries}
\subsection{Concepts and properties}
\begin{description}[leftmargin=*]
\item[Fourier transform.] 
Let $f$ be a function on $G$, its \emph{Fourier transform in $G$} is the function on $G$ defined as
$$\hat f(t)=\sum_{s\in G}f(s)\chi_s(t), \quad t\in G.$$
Viewing $f$ as a vector in $\mathbb C^{|G|}$ indexed by $G$,  we also have $\hat f=F_Gf$. If $f=\mathbf 1_A$ is the characteristic function of $A\subseteq G$, then its Fourier transform is accordingly
$$\F{A}(t)=\sum_{a\in A}\chi_a(t).$$

\item[Zero set.] The \emph{zero set} of a function $f$ is the set of all its zeros and denoted by
$$Z(f)=\{x: f(x)=0\}.$$

\item[Proper difference set.] The \emph{proper difference set} of $A\subseteq \mathbb Z_n$ is defined as 
$$\Delta A=\{a-a': a,a'\in A, a\neq a'\}.$$
It is also clear from the definition of spectrality that 
\begin{equation} \label{EqS}
(A,S) \text{ being a spectral pair} \quad\Leftrightarrow\quad |A|=|S| \text{ and } \Delta S\subseteq Z(\F{A}).
\end{equation}
The condition $\Delta S\subseteq Z(\F{A})$ is an alternative way of stating that $F_G[A,S]$ has mutually orthogonal columns. 

\item[Vanishing sums] A linear combination of $n$-th roots of unity over non-negative integers (i.e., $\sum_{k=0}^{n-1}c_k\zeta_n^k$ with $c_k\in\mathbb Z^{+}\cup\{0\}$) that evaluates to $0$ is called a \emph{vanishing sum of $n$-th roots of unity}. The quantity $\sum_{k=0}^{n-1}c_k$ is called the \emph{length of the vanishing sum}. We shall call the term $\zeta_n^k$ \emph{active} in the vanishing sum if its coefficient $c_k$ is non-zero.

\begin{Prop}(\cite[Main Theorem]{lam2000}) \label{PropV}
The length of a vanishing sum of $n$-th roots of unity must be in the span of prime divisors of $n$ over $\mathbb N$, i.e., if $n=p_1^{a_1}\ldots p_k^{a_k}$ is the prime factorization of $n$, then any possible length must be in the set $\mathbb N p_1+\ldots+\mathbb Np_k$.
\end{Prop}

\begin{Prop}(\cite[Theorem 3.3]{lam2000}) \label{PropVP}
Let $p$ be a prime number and $k\in\mathbb N$, a length $p$ vanishing sum of $p^k$-th roots of unity must be composed of $p$ number of active terms that are vertices of a regular $p$-gon on the complex plane.
\end{Prop}
\end{description}

\subsection{A ring homomorphism}
Let $\Phi_n$ denote the $n$-th cyclotomic polynomial. Given a ring $R$ and elements $a_1,\ldots,a_k$ of $R$, we use the notation $\bra{a_1,\ldots,a_k}$ for the ideal generated by $a_1,\ldots, a_k$ in $R$. The following is probably straightforward for experts on algebra. We did not manage to find a source that we can cite verbatim for the statement, thus we include a proof to make the paper self-contained.
\begin{Prop} \label{PropR}
Suppose $n=mp^k$, where $m,n,p,k\in\mathbb N$ and $p$ is a prime number that does not divide $m$, then we have
$$\mathbb Z[\zeta_n]/\bra{1-\zeta_{p^k}}\cong\mathbb Z[\zeta_m]/\bra{p}.$$
\end{Prop}

\begin{proof}
Since $p,m$ are co-primes, we have $\mathbb Z[\zeta_n]=\mathbb Z[\zeta_m,\zeta_{p^k}]$, and the minimal polynomial of $\zeta_{p^k}$ over $\mathbb Q(\zeta_m)$ is still $\Phi_{p^k}$, therefore we have
$$\mathbb Z[\zeta_n]=\mathbb Z[\zeta_{mp^k}]\cong\mathbb Z[\zeta_m][x]/\bra{\Phi_{p^k}(x)},$$
where the isomorphism is given by the evaluation map $x\mapsto \zeta_{p^k}$. This shows that the ideal $\bra{1-\zeta_{p^k}}$ in $\mathbb Z[\zeta_n]$ is the ideal $\bra{1-x}$ in $\mathbb Z[\zeta_m][x]/\bra{\Phi_{p^k}(x)}$, i.e., 
\begin{equation} \label{EqIso}
\mathbb Z[\zeta_n]/\bra{1-\zeta_{p^k}}\cong\mathbb Z[\zeta_m][x]/\bra{\Phi_{p^k}(x),1-x}.
\end{equation}
Next, consider the evaluation map $\psi: \mathbb Z[\zeta_m][x]\to\mathbb Z[\zeta_m]/\bra{p}$ defined as
$$\psi: f(x)\mapsto f(1) \bmod p.$$
Clearly $\psi$ is a surjective ring homomorphism. Since $1-1=0$ and $\psi(1)=p=0 \pmod p$, we see that 
\begin{equation} \label{EqKer}
\bra{\Phi_{p^k}(x),1-x}\subseteq \ker(\psi).
\end{equation}
On the other hand, if $f\in\ker(\psi)$, then $f(1)=pc$ for some $c\in\mathbb Z[\zeta_m]$. Notice that there exists some $h(x)\in\mathbb Z[\zeta_m][x]$ such that
$$p-\Phi_{p^k}(x)=\sum_{j=0}^{p-1}(1-x^{jp^{k-1}})=(1-x)h(x)$$
holds. Using polynomial division, we also see that there exists some $g(x)\in\mathbb Z[\zeta_m][x]$ such that $f$ can be further written as
$$f(x)=g(x)(1-x)+f(1)=g(x)(1-x)+pc=g(x)(1-x)+c\Phi_{p^k}(x)+c(1-x)h(x),$$
which shows $f\in\bra{\Phi_{p^k}(x),1-x}$, i.e., $ \ker(\psi)\subseteq\bra{\Phi_{p^k}(x),1-x}$. Together with \eqref{EqKer}, we obtain
$$\bra{\Phi_{p^k}(x),1-x}=\ker(\psi).$$ 
Then by the first isomorphism theorem of rings we get ($\mathrm{Im}(\psi)$ means the image of $\psi$)
$$\mathbb Z[\zeta_m][x]/\bra{\Phi_{p^k}(x),1-x}=\mathbb Z[\zeta_m][x]/\ker(\psi)\cong\mathrm{Im}(\psi)=\mathbb Z[\zeta_m]/\bra{p}.$$
Combing it with \eqref{EqIso} finishes the proof.
\end{proof}

\section{Main result}
Let $\ord(g)$ be the order of the element $g$ in a finite Abelian group $G$, and let 
$$M(G)=\max_{g\in G}\ord(g)$$
be the maximal element order of $G$ (in this case it also equals the exponent of $G$). It is then clear from \eqref{EqChi} that every entry of $F_G$ is an $M(G)$-th root of unity.

\begin{Lm} \label{LmM}
Let $A$ be a subset of a finite Abelian group $G$, and let $p_{min}$ be the smallest prime divisor of $|G|$. If $|A|<p_{min}$, then $A$ is not spectral in $G$.
\end{Lm}

\begin{proof}
Assume the contrary that $A$ is spectral, and $S$ is a spectrum of $A$. Take an arbitrary $s\in\Delta S$, by \eqref{EqS} we have $\F{A}(s)=0$, which means $\F{A}(s)=\sum_{a\in A}\zeta_{M(G)}^{as}$ is a vanishing sum of $M(G)$-th roots of unity with length $|A|$, but by Proposition \ref{PropV}, the minimal length of such vanishing sum is $p_{min}$, which is assumed to be larger than $|A|$, thus a contradiction.
\end{proof}

\begin{Lm} \label{LmP}
Let $A$ be a subset of a finite Abelian $p$-group $G_p$, if $|A|=p$ and there exists some $s\in G$ such that $\F{A}(s)=0$ holds, then $A$ is a tile in $G_p$.
\end{Lm}

\begin{proof}
$G_p$ is a $p$-group, therefore $M(G_p)=p^k$ for some $k\in\mathbb N$. Without loss of generality (by translation) we also may assume $0\in A$. 

The map $\varphi: g\mapsto \chi_s(g)$ is a surjective group homomorphism from $G_p$ to the multiplicative cyclic group $H=\{\chi_s(g)\}_{g\in G}$ (which is a cyclic $p$-group whose order equals the order of $\chi_s$ in the dual of $G_p$). By Proposition \ref{PropVP}, the set $A'=\{\chi_s(a)\}_{a\in A}$ is the set of vertices of a regular $p$-gon (which also shows that $\varphi$ is injective on $A$). Since $0\in A$, the only set of such vertices must be $A'=\{1,\zeta_p,\ldots,\zeta_p^{p-1}\}$, which is clearly a tiling set in $H$ (since $H$ is a cyclic $p$-group). 

Suppose $B'$ is tiling complement of $A'$ in $H$, and $B$ is the set formed by taking one representative from the pre-image $\varphi^{-1}(b')$ for each $b'\in B'$, then we have $A\oplus B\oplus \ker(\varphi)=G_p$, which shows that $A$ is a tile in $G_p$.  
\end{proof}

\begin{proof}[\textbf{Proof of Theorem \ref{ThmMain}}]
Write $G$ into
$$G=G_m\times G_p,$$
where $G_p$ is the maximal $p$-subgroup in $G$ and $p$ does not divide $|G_m|$. In particular, $G_p$ is non-trivial by Sylow's first theorem. If $|G_m|=1$, then Lemma \ref{LmP} already shows that $A$ is a tile in $G$. Hence we only need to focus on the case that $|G_m|>1$. For convenience let us denote 
$$n=M(G), \quad p^k=M(G_p), \quad m=M(G_m).$$  
Hence $n=mp^k$ and every prime divisor of $m$ is strictly large than $p$. Suppose $S$ is a spectrum of $A$, we write $a\in A$ and $s\in \Delta S$ into 
$$a=(a_m,a_p), \quad s=(s_m,s_p)$$
with $a_m,s_m\in G_m$ and $a_p, s_p\in G_p$. By \eqref{EqS} we have $\F{A}(s)=0$, i.e.,
\begin{equation} \label{EqFASG}
\sum_{a\in A}\zeta_m^{a_m\cdot s_m}\cdot \zeta_{p^k}^{a_p\cdot s_p}=0.
\end{equation}

Let $\tau$ be the quotient map from $\mathbb Z[\zeta_n]$ to $\mathbb Z[\zeta_n]/\bra{1-\zeta_{p^k}}$. As analyzed in Proposition \ref{PropR}, $\tau$ maps $\zeta_{p^k}$ to $1$ and reduce modulo $p$. Applying $\tau$ on $\eqref{EqFASG}$ we obtain
\begin{equation} \label{EqFASM}
\sum_{a\in A}\zeta_m^{a_m\cdot s_m}=0 \pmod p.
\end{equation}

Now there are two cases:
\begin{enumerate}[leftmargin=*, label=(\roman*)]
\item $\sum_{a\in A}\zeta_m^{a_m\cdot s_m}=pg$ for some $g\in\mathbb Z[\zeta_m]\setminus\{0\}$. \label{ItemM1}
\item $\sum_{a\in A}\zeta_m^{a_m\cdot s_m}=0$. \label{ItemM2}
\end{enumerate}

If \ref{ItemM2} would hold for every $s_m\in\Delta S_m$, then since its left-hand side is simply the inner product between columns in the matrix 
$$M=[\zeta_m^{a_m\cdot s_m}]_{a\in A, s\in S},$$
we see that $M$ must be Hadamard. Consequently if we set
$$A_m=\{a_m: a=(a_m,a_p)\in A\}, \quad S_m=\{s_m: s=(s_m,s_p)\in S\},$$
then the projections $A\to A_m$ and $S\to S_m$ must be necessarily injective, otherwise $M$ would have identical rows/columns and become singular. Observe that in this case we also have $M=F_{G_M}[A_m,S_m]$, thus $F_{G_M}[A_m,S_m]$ is Hadamard, which indicates that $(A_m,S_m)$ is a spectral pair in $G_m$, but then by our assumption on the size of $A$ we would have $|A_m|=|A|=p$ is less than the smallest prime divisor of $m$, which contradicts Lemma \ref{LmM}.

Therefore \ref{ItemM1} shall hold for at least one element $s^*=(s_m^*,s_p^*)\in\Delta S$. As an element of $\mathbb Z[\zeta_m]\setminus\{0\}$, $pg$ takes the form
$$pg=p\sum_{j=0}^{m-1}c_j\zeta_m^j, \quad c_j\in\mathbb Z.$$
The set of coefficients $\{c_j\}_{j=0}^{m-1}$ need not be unique, therefore to be able to proceed, we shall specify that we work with a set of coefficients that is obtained by reducing the summation $\sum_{a\in A}\zeta_m^{a_m\cdot s_m^*}$, and the reduction shall be carried out by using only two operations: repetitively cancelling out vanishing subsums, and combining like terms. Then there are two assertions we can make on such a set of coefficients $\{c_j\}_{j=0}^{m-1}$:

\begin{enumerate}[leftmargin=*, label=(\alph*)]
\item \label{ItemA} If $m$ were even, then a single term can be represented in two different ways, for example we would have $\zeta_m=-\zeta_m^{1+m/2}$ in such case. In particular, this may introduce negative coefficients. However, since $p$ is already the smallest prime divisor, every prime divisor of $m$ shall be at least $3$, hence $m$ must be odd, which rules out such ambiguity. Therefore, if we only combine like terms and cancel out vanishing subsums when we reduce the summation $\sum_{a\in A}\zeta_m^{a_m\cdot s_m^*}$ (and e.g., do not introduce negative coefficients by applying substitutions such as $1+\zeta_3=-\zeta_3^2$), then we can keep every $c_j$ a non-negative integer.  

\item \label{ItemB} Depending on how vanishing subsums are taken, the set of coefficients $\{c_j\}_{j=0}^{m-1}$ still need not be unique, but as long as we only cancel out vanishing subsums (and e.g., do not increase the number of active terms by applying substitutions such as $\zeta_3^2=-1-\zeta_3$), we can keep the number of active terms non-increasing, then regardless of the choice of vanishing subsums, we can alway get
$$p\sum_{j=0}^{m-1}|c_j|\le |A|=p.$$
\end{enumerate}

Together \ref{ItemA} and \ref{ItemB} suggest that there can be only one non-zero coefficient among $c_0,\ldots,c_{m-1}$, and it must equal $1$. Denote this element by $c_{j^*}$. This implies that 
$$\zeta_m^{a_m\cdot s_m^*}=\zeta_m^{j^*},$$
holds for every $a=(a_m,a_p)\in A$. Plugging it back into \eqref{EqFASG} we obtain
\begin{equation} \label{EqFASP}
0=\sum_{a\in A}\zeta_m^{a_m\cdot s_m^*}\cdot \zeta_{p^k}^{a_p\cdot s_p^*}=\zeta_m^{j^*}\sum_{a\in A}\zeta_{p^k}^{a_p\cdot s_p^*}.
\end{equation}
The summation $\sum_{a\in A}\zeta_{p^k}^{a_p\cdot s_p^*}$ is hence a vanishing sum of $\zeta_{p^k}$ of length $|A|=p$. By Proposition \ref{PropVP}, the set $\{\zeta_{p^k}^{a_p\cdot s_p^*}\}_{a=(a_m,a_p)\in A}$ is the set of vertices of a regular $p$-gon, consequently the projection from $A$ to
$$A_p=\{a_p: a=(a_m,a_p)\in A\}$$
must be injective (since $|A_p|=p=|A|$), then we notice that $\sum_{a\in A}\zeta_{p^k}^{a_p\cdot s_p^*}$ is simply $\zeta_m^{j^*}\F{A_p}(s_p^*)$, where the Fourier transform $\F{A_p}$ is taken in $G_p$, and \eqref{EqFASP} reduces to
$$0=\F{A_p}(s_p^*).$$
By Lemma \ref{LmP}, we see that $A_p$ is a tiling set in $G_p$. Now the projection $\varphi: a=(a_m,a_p)\mapsto a_p$ is a surjective group homomorphism from $G$ to $G_p$, it is injective on $A$ and its image $\varphi(A)=A_p$ is tiling, thus $A$ must also be tiling in $G$. Indeed, if $B_p$ is a tiling complement of $A_p$ in $G_p$, and let $B$ be the set formed by taking one representative from the pre-image $\varphi^{-1}(b_p)$ for each $b_p\in B_p$, then we have
$$A\oplus B\oplus \ker(\varphi)=G.$$
\end{proof}

The equation $a_m\cdot s_m^*=j^*$ may admit more than one solution of $a_m$, but the regular $p$-gon condition indicates that elements of $p$-power orders in $\Delta A$ must have the same order, and therefore $A$ satisfies the Coven-Meyerowitz T1 and T2 property introduced in \cite{coven1999} if $G$ is cyclic. \\

\section*{Tool Use}
\textbf{AI statement:} Proposition \ref{PropR} is suggested by Gemini 4 Hydrogen (the free tier) offered in Hong Kong. There is no other use of AI in the preparation of this paper.

\section*{Acknowldgement}
The author would like to thank Mamateli Kadir (KSU) for the hospitality in Kashgar.

\end{document}